\documentclass[11pt,a4paper]{article}
\usepackage[margin=2.4cm]{geometry}
\usepackage{amsmath,amssymb,amsthm,mathtools,booktabs,enumitem,graphicx}
\usepackage[colorlinks=true,linkcolor=blue,citecolor=blue,urlcolor=blue]{hyperref}
\newtheorem{theorem}{Theorem}\newtheorem{proposition}[theorem]{Proposition}\newtheorem{lemma}[theorem]{Lemma}
\newtheorem{corollary}[theorem]{Corollary}
\theoremstyle{remark}\newtheorem{remark}[theorem]{Remark}
\newcommand{\1}{\mathbf{1}}\newcommand{\Nin}{N_{\rm in}}\newcommand{\Nout}{N_{\rm out}}
\newcommand{\Pent}{P_a}
\title{\textbf{Returns Are Free}\\[3pt]\large Population gain, relative-entropy loss and first-entry probability\\ in Markov jump processes}
\author{Dima Gretsky\\\small\texttt{dmitrygretsky@gmail.com}}
\date{}
\begin{document}\maketitle

\begin{abstract}
For a finite continuous-time Markov chain relaxing towards its stationary law $\pi$ from an arbitrary initial law $p_0$, we prove that the
gain of the population of any state $a$ over a time window $[0,t]$ obeys
\[
\bigl(p_t(a)-p_0(a)\bigr)_+^2\ \le\ 2\,\Sigma(t)\,\Pr_{p_0}\!\bigl(X_0\ne a,\ \tau_a\le t\bigr),
\]
where $\Sigma(t)=D(p_0\|\pi)-D(p_t\|\pi)$ is the non-adiabatic (Hatano--Sasa) entropy production and $\tau_a$ the first time the chain is at $a$.
No detailed balance is assumed, the deviation from equilibrium is arbitrary, and the constant $2$ cannot be improved. A one-line
speed-limit argument gives the same inequality with the probability of first entry replaced by the expected number of entries into $a$;
our result says that \emph{returns to $a$ cost nothing}: only the mass that reaches $a$ for the first time limits what $a$ can gain. As a
corollary the growth $g$ of the largest population excess satisfies $g\le\sqrt{2\Sigma(1-p_0(a))}\le\sqrt{2\Sigma}$ at any distance from
equilibrium, which extends a near-equilibrium result of our earlier work. The constant $\sqrt2$ here is also sharp, even near equilibrium: on rings with one slow state, completed by a frozen reservoir, the leader growth comes arbitrarily close to $\sqrt{2\Sigma}$. The proof combines a renewal decomposition of the population
of $a$, a comparison lemma, and a dissipation estimate on a lifted chain that records whether $a$ has been visited, in which the
reference law is a non-stationary solution. We compare the bound with thermokinetic relations: when the edges at $a$ satisfy detailed
balance, these give a bound that is tighter at short times, while ours is tighter at long times by a factor growing linearly in $t$.
\end{abstract}

\section{Introduction}

How much can the population of a single state grow while a Markov chain relaxes, and what does the growth cost? Thermodynamic speed limits
\cite{SFS2018,VoVuHasegawa2020} answer the global version of this question: the distance travelled by the distribution is bounded by the
entropy production times the dynamical activity, the expected number of jumps. Restricted to the edges into one state, the same argument
gives the leader-restricted kinetic bound of \cite[Theorem~9]{W3} and, for a single state $a$ (Proposition~\ref{prop:baseline}),
\[
\bigl(p_t(a)-p_0(a)\bigr)_+^2\ \le\ 2\,\Sigma(t)\,\Nin(t),
\]
with $\Nin(t)$ the expected number of jumps into $a$ during $[0,t]$. The kinetic factor grows linearly with $t$.

The main result of this note (Theorem~\ref{thm:main}) replaces $\Nin$ by the probability that the chain, started outside $a$, enters $a$ at
all before time $t$. This factor is at most $1-p_0(a)$ for every $t$. The second, third and later visits to $a$ do not enter the bound: they
carry mass that has already been to $a$, and that mass cannot add to the gain without being paid for again. In this sense returns are free. (They are not free physically: excursions and returns may dissipate. What is free is that they do not enter the kinetic factor of the bound.)
The constant $2$ is sharp (Proposition~\ref{prop:sharp}).

\paragraph{Context.} The question arose from the Shiraishi--Saito bound \cite{ShiraishiSaito2019}: under detailed balance it gives, with
Pinsker's inequality, $g\le\sqrt{\Sigma/2}$ for the growth $g$ of the largest population excess $\max_i(p_i-\pi_i)$. In \cite{W3} we asked
what survives under driving, and in \cite{W3II} we proved $g\le\sqrt{2\Sigma}$ to leading order near equilibrium. Here we obtain this at
arbitrary deviation (Corollary~\ref{cor:leader}), with a shorter proof that also recovers the hitting-probability bound of \cite{W3II}
(Remark~\ref{rem:neareq}). We also show that the leader constant is sharp (Theorem~\ref{thm:leadersharp}), which settles the question of a universal constant raised in \cite[Section~10, item~2]{W3} and the sharpness question for the near-equilibrium bound of \cite{W3II}: $C=2$ in $g\le C\sqrt{\Sigma/2}$, and no smaller constant works. The finite-deviation bound $g\le\sqrt{\Sigma/2}$ for three states \cite[Conjecture~2]{W3} is not addressed here.

\paragraph{Relation to other bounds.} Thermokinetic relations \cite{DelvenneFalasco2024} bound the non-adiabatic entropy production by
statistics of transition-weighted observables. Applied to the observable that counts entries into and exits from $a$, they give
$(\Delta p_a)^2\le\Sigma(\Nin+\Nout)/2$ when the edges at $a$ satisfy detailed balance (Section~\ref{sec:compare}). That bound is tighter than
ours at short times; ours is tighter at long times and needs no detailed balance. First-passage thermodynamic uncertainty relations
\cite{PalReuveniRahav2021}, dissipation--time uncertainty relations \cite{FalascoEsposito2020} and second laws at stopping times
\cite{NeriRoldanJulicher2017,NeriRoldanPigolottiJulicher2019} constrain fluctuations or mean values of first-passage times, mostly in
steady states; they do not bound the gain of a population by the probability of first entry. The identity for the relative entropy of two
solutions of one master equation used in Step~3 is standard \cite{HilderPeletierSharmaTse}; what is new is its use on a lifted chain with a
non-stationary reference. We are not aware of an earlier statement of Theorem~\ref{thm:main}.

\section{Setting and results}\label{sec:setting}

Let $X$ be a time-homogeneous continuous-time Markov chain on a finite set with at least two states and irreducible generator $Q$; $Q_{ij}$
is the rate $j\to i$, $q_i=-Q_{ii}$, and $Q\pi=0$. For an initial law $p_0$ (zero entries allowed) let $p_s=e^{sQ}p_0$ and
\[
\Sigma(t)=D(p_0\|\pi)-D(p_t\|\pi)\ \ge 0,\qquad D(p\|q)=\sum_ip_i\ln\frac{p_i}{q_i}.
\]
For autonomous relaxation, $\Sigma(t)$ is the non-adiabatic entropy production \cite{HatanoSasa2001,EspositoVandenBroeck2010}. Fix a
state $a$, let $\tau_a=\inf\{s\ge0:X_s=a\}$, and
\[
\Pent(t)=\Pr_{p_0}\bigl(X_0\ne a,\ \tau_a\le t\bigr)
\]
be the probability that the chain starts outside $a$ and reaches $a$ by time $t$.

\begin{theorem}\label{thm:main}
For every finite irreducible chain, every initial law $p_0$, every state $a$ and every $t\ge0$,
\begin{equation}\label{eq:main}
\bigl(p_t(a)-p_0(a)\bigr)_+^2\ \le\ 2\,\Sigma(t)\,\Pent(t).
\end{equation}
\end{theorem}

\begin{corollary}[Leader growth at any deviation]\label{cor:leader}
Let $g=\max_i(p_t-\pi)_i-\max_i(p_0-\pi)_i$ and let $a$ maximize $(p_t-\pi)_a$. Then
\[
g\ \le\ \sqrt{2\,\Sigma(t)\,\bigl(1-p_0(a)\bigr)}\ \le\ \sqrt{2\,\Sigma(t)} .
\]
\end{corollary}
\begin{proof}
$g\le(p_t-\pi)_a-(p_0-\pi)_a=p_t(a)-p_0(a)$, and $\Pent(t)\le\Pr_{p_0}(X_0\ne a)=1-p_0(a)$.
\end{proof}

The proof yields a slightly stronger statement. For $z>1$ put
\[
\kappa(z)=\frac{(z-1)^2}{z\,(z\ln z-z+1)}\ \in(0,2),\qquad \kappa(z)\to2\ \ (z\downarrow1),
\]
and let $\varphi_\nu(s)$ denote the density of the first entry into $a$ at time $s$ of the mass of $\nu$ that starts outside $a$, so that
$\int_0^t\varphi_{p_0}=\Pent(t)$. Let $x(s)=p_s(a)/\pi_a$ and $r_0(s)=\varphi_{p_0}(s)/\varphi_\pi(s)$.

\begin{proposition}[Refinement]\label{prop:refine}
\(
\bigl(p_t(a)-p_0(a)\bigr)_+^2\le\Sigma(t)\displaystyle\int_{\{r_0>x\}\cap[0,t]}\varphi_{p_0}(s)\,\kappa\bigl(r_0(s)/x(s)\bigr)\,ds .
\)
\end{proposition}
Since $\kappa<2$, this implies Theorem~\ref{thm:main}. It is strictly sharper when the first-entry flux of $p_0$ differs strongly from
$x\,\varphi_\pi$.

\begin{proposition}[Sharpness]\label{prop:sharp}
No constant $C<2$ makes $(p_t(a)-p_0(a))_+^2\le C\,\Sigma(t)\Pent(t)$ hold for all finite chains, initial laws and times.
\end{proposition}

\begin{theorem}[Sharpness for the leader]\label{thm:leadersharp}
No constant $C<2$ makes $g^2\le C\,\Sigma(t)$ hold for all finite chains, initial laws and times, even in the limit $p_0\to\pi$. Equivalently,
the supremum over finite chains of the near-equilibrium leader efficiency $\lim_{\varepsilon\to0}g/\sqrt{\Sigma/2}$ of \cite{W3} equals $2$.
\end{theorem}
The upper bound is Corollary~\ref{cor:leader} (near equilibrium it is \cite{W3II}); the lower bound is proved in Section~\ref{sec:leader}.

\begin{remark}[Near equilibrium]\label{rem:neareq}
Let $T=e^{tQ}$, $\Pi=\mathrm{diag}(\pi)$, $G=\Pi^{-1}-T^{\mathsf T}\Pi^{-1}T$, and
$c_a(t)=\sup_{\sum w=0}((Tw)_a-w_a)^2/w^{\mathsf T}Gw$; in the notation of \cite{W3,W3II}, $c_a=\frac14(A)_a^2$ with $(A)_a$ the leader certificate. For $p_0=\pi+\varepsilon w$ and
$\varepsilon\to0$ one has $p_t(a)-p_0(a)=\varepsilon((Tw)_a-w_a)$, $\Sigma=\varepsilon^2\,w^{\mathsf T}Gw/2+O(\varepsilon^3)$ (from $D(\pi+\varepsilon w\|\pi)=\varepsilon^2w^{\mathsf T}\Pi^{-1}w/2+O(\varepsilon^3)$) and
$\Pent\to\Pr_\pi(X_0\ne a,\tau_a\le t)$. Theorem~\ref{thm:main} therefore gives
\[
c_a(t)\ \le\ \Pr_\pi\bigl(X_0\ne a,\ \tau_a\le t\bigr),
\]
the hitting-probability bound of \cite{W3II}, which was proved there, together with a sharper excursion-resolved bound, through a lift to a piecewise-deterministic process and a Volterra-type dual
certificate.
\end{remark}

\begin{remark}[Scope]
Time homogeneity is used in Step~1 (all excursions from $a$ have the same law). Finiteness is used for continuity and positivity of the
first-entry densities. Detailed balance is not used anywhere. The single-state case is trivial and excluded.
\end{remark}

\section{Comparison with speed limits and thermokinetic relations}\label{sec:compare}

\begin{proposition}[Per-state speed limit]\label{prop:baseline}
With $\Nin(t)=\int_0^t\sum_{y\ne a}Q_{ay}\,p_s(y)\,ds$, the expected number of jumps into $a$ on $[0,t]$,
\[
\bigl(p_t(a)-p_0(a)\bigr)_+^2\ \le\ 2\,\Sigma(t)\,\Nin(t).
\]
\end{proposition}
\begin{proof}
Write $r=p/\pi$ and $k_y=Q_{ay}\pi_y$. Stationarity gives $\dot p_a=\sum_{y\ne a}k_y(r_y-r_a)$. Identity~\eqref{eq:diss} below, with $q=\pi$
and only the edges into $a$ kept, gives $\dot\sigma:=-\tfrac{d}{ds}D(p_s\|\pi)\ge\sum_yk_yB(r_y,r_a)$, where
$B(r,x)=r\ln(r/x)-r+x$. By Lemma~\ref{lem:kappa}, $(r-x)^2\le2rB(r,x)$ for $r>x$. Cauchy--Schwarz gives
$\dot p_a\le\sum_yk_y(r_y-r_a)_+\le\sqrt{2\dot\sigma\sum_yk_yr_y}$, and $\sum_yk_yr_y=\sum_yQ_{ay}p_s(y)$. Integrate and apply
Cauchy--Schwarz in time. (For $s>0$ all entries of $p_s$ are positive, so the computation is valid on $(0,t]$; let the lower limit tend to $0$.)
\end{proof}

Proposition~\ref{prop:baseline} is a single-state analogue of \cite[Theorem~9]{W3}, which bounds the leader growth $g$ and restricts the activity further, to jumps into the current leader from states with a larger density ratio. Near equilibrium it reduces to the traffic certificate $c_a(t)\le q_a\pi_at$ of \cite{W3II}. Since every path that starts outside $a$ and enters $a$ makes at least one entry, $\Pent\le\Nin$. Theorem~\ref{thm:main} thus strengthens
Proposition~\ref{prop:baseline} by discarding all returns. Both have the constant $2$, and both are sharp: on the directed cycle of
Section~\ref{sec:sharp}, $\Nin/\Pent\to1$ as $t\to0$. At long times $\Nin$ grows linearly in $t$ while $\Pent\le1-p_0(a)$.

\paragraph{Thermokinetic relations.} Delvenne and Falasco \cite{DelvenneFalasco2024} prove, for time-varying rates (\cite[Eq.~(79) of the arXiv version]{DelvenneFalasco2024}),
$\Delta\sigma_{\rm NA}\ge K\,h(|\!\int\langle f\rangle|/K)$ with $K=\int\langle|f|\rangle\,dt$, for transition weights $f$ that are
antisymmetric under time reversal, bounded by $f_{\max}=1$, and satisfy a flow condition with respect to the stationary flow: at every
state, for every value $z$, the stationary flow of transitions of value $z$ entering the state equals the flow of value $-z$ leaving it.
Take $f=+1$ on jumps into $a$ and $-1$ on jumps out of $a$. At $a$ the condition is stationarity; at $y\ne a$ it requires
$\pi_yQ_{ay}=\pi_aQ_{ya}$, i.e.\ detailed balance on the edges at $a$. Under this condition, with Pinsker's $h(x)=2x^2$ and
$\Delta\sigma_{\rm NA}=\Sigma$, one obtains
\begin{equation}\label{eq:DF}
\bigl(p_t(a)-p_0(a)\bigr)^2\ \le\ \Sigma(t)\,\frac{\Nin(t)+\Nout(t)}{2},
\end{equation}
with $\Nout$ the expected number of jumps out of $a$. (The reduction of their flow condition to detailed balance at $a$ is ours; their condition is stated in words. Numerically \eqref{eq:DF} holds on all
reversible chains we tested, with maximal ratio $0.9987$, and fails on the directed cycle, where the flow condition is violated.) On
reversible chains with random initial laws, the median of (right-hand side of \eqref{eq:DF})/(right-hand side of \eqref{eq:main}) is:

\begin{center}
\begin{tabular}{lcccc}\toprule
$q_at$ & $0.1$ & $1$ & $10$ & $100$\\\midrule
median ratio & $0.33$ & $0.49$ & $2.2$ & $18.5$\\
cases where \eqref{eq:DF} is tighter & $100\%$ & $96\%$ & $8\%$ & $0\%$\\\bottomrule
\end{tabular}
\end{center}

\begin{figure}[t]\centering
\includegraphics[width=0.62\textwidth]{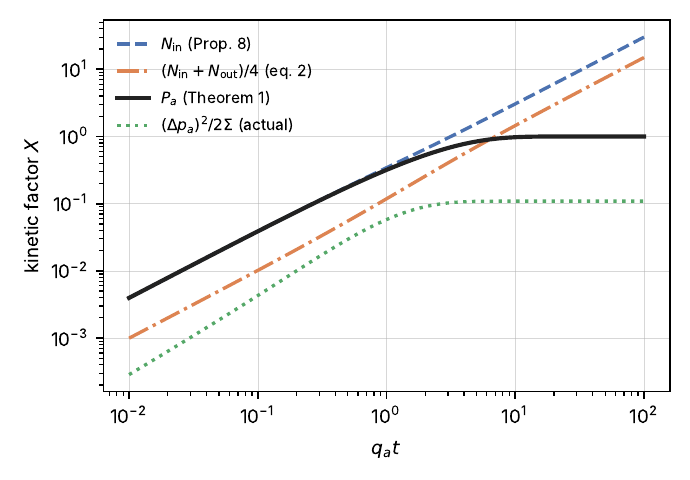}
\caption{Kinetic factors $X$ in bounds of the form $(\Delta p_a)_+^2\le2\Sigma X$, for a reversible five-state chain relaxing from $p_0$
uniform on the states other than $a$ (so $p_0(a)=0$). Lower is tighter; every curve lies above the actual value (dotted). $P_a$ (Theorem~\ref{thm:main})
coincides with $\Nin$ at short times and saturates at $1-p_0(a)$; $\Nin$ and the thermokinetic factor $(\Nin+\Nout)/4$ of \eqref{eq:DF}
grow linearly. Here \eqref{eq:DF} is tighter for $q_at\lesssim6$ and Theorem~\ref{thm:main} beyond.}\label{fig:factors}
\end{figure}

Figure~\ref{fig:factors} shows a typical example. The two bounds are complementary. When the edges at $a$ are in detailed balance, \eqref{eq:DF} is tighter at short times by a factor
$2$--$3$, because it uses the dissipation on both the entry and the exit edges. At long times \eqref{eq:main} is tighter, by a factor growing
linearly in $t$, because it ignores returns. Without detailed balance at $a$, \eqref{eq:DF} is not available. Whether a single bound
interpolates between the two is open (Section~\ref{sec:open}). Inequality~\eqref{eq:DF} is a single-state analogue, with the full traffic at $a$, of the two-way-traffic bound $g\le\sqrt{\Sigma\mathcal A_{\rm tr}/2}$ that \cite[Section~5 and Section~10, item~5]{W3} observed numerically and left open. The single-state version follows from \cite{DelvenneFalasco2024} under detailed balance at $a$ and fails without it (directed cycle). This does not settle the leader form of \cite{W3}: there the traffic is restricted to the leader's edges with larger density ratio, and on the directed cycle, whose stationary law is uniform, the largest excess cannot grow at all \cite[Proposition~4]{W3}.

\section{Proof of Theorem~\ref{thm:main} and Proposition~\ref{prop:refine}}\label{sec:proof}

Let $f$ be the density of the length of an excursion from $a$ (the return time to $a$ after a jump out of $a$, started from the law
$Q_{ja}/q_a$, $j\ne a$), $F$ its distribution function and $\bar S=1-F$. For a finite irreducible chain these are continuous and
$\bar S>0$. Put $B(r,x)=r\ln(r/x)-r+x\ge0$ for $r\ge0$, $x>0$.

\paragraph{Step 1: renewal decomposition.} Entries into $a$ during $[s,s+ds]$ are first entries of mass that started outside $a$, at rate
$\varphi_{p_0}(s)$, or returns of mass that left $a$ at some $u<s$. Departures occur at rate $q_ap_a(u)$ and, by the strong Markov property,
excursions are independent with density $f$. Hence
\begin{equation}\label{eq:renewal}
\dot p_a(s)=\varphi_{p_0}(s)+q_a\int_0^sp_a(u)f(s-u)\,du-q_ap_a(s).
\end{equation}
Mass that starts at $a$ is contained in $p_a(u)$ and enters the integral after its first departure. For $p_0=\pi$ the left side vanishes and
$\int_0^sf=F(s)$, so $\varphi_\pi(s)=q_a\pi_a\bar S(s)>0$. Dividing \eqref{eq:renewal} by $\pi_a$,
\begin{equation}\label{eq:x}
\dot x(s)=\frac{\varphi_{p_0}(s)-x(s)\varphi_\pi(s)}{\pi_a}+q_a\int_0^sf(s-u)\bigl(x(u)-x(s)\bigr)\,du .
\end{equation}

\paragraph{Step 2: comparison.}
\begin{lemma}\label{lem:comparison}
Let $y(s)=x(0)+\pi_a^{-1}\int_0^s[\varphi_{p_0}(v)-x(v)\varphi_\pi(v)]_+\,dv$. Then $x\le y$ on $[0,t]$, and consequently
\begin{equation}\label{eq:step2}
p_t(a)-p_0(a)\ \le\ \int_0^t\varphi_\pi(s)\bigl(r_0(s)-x(s)\bigr)_+\,ds .
\end{equation}
\end{lemma}
\begin{proof}
$x$ and $y$ are $C^1$ and $y$ is nondecreasing. Fix $\epsilon,K>0$ and let $y_\epsilon=y+\epsilon e^{Ks}$, which is strictly increasing,
with $x(0)<y_\epsilon(0)$. Suppose $s^*$ is the first time with $x(s^*)=y_\epsilon(s^*)$. For $u<s^*$, $x(u)\le y_\epsilon(u)\le
y_\epsilon(s^*)=x(s^*)$, so the integral in \eqref{eq:x} is $\le0$ at $s^*$, while the first term is $\le\dot y(s^*)$. Hence
$\dot x(s^*)\le\dot y(s^*)<\dot y_\epsilon(s^*)$, contradicting $x-y_\epsilon<0$ on $[0,s^*)$ and $=0$ at $s^*$. Let $\epsilon\to0$. Then
$p_t(a)-p_0(a)=\pi_a(x(t)-x(0))\le\pi_a(y(t)-y(0))$, which is \eqref{eq:step2}.
\end{proof}
The lemma does not assume that $x$ is monotone.

\paragraph{Step 3: dissipation carried by first entries.} We use the following identity: for two solutions $p,q$ of $\dot p=Lp$, $\dot q=Lq$ on
a finite set, with $q>0$ and $r=p/q$,
\begin{equation}\label{eq:diss}
\frac{d}{ds}D(p\|q)=-\sum_{i\ne j}L_{ij}\,q_j\,B(r_j,r_i).
\end{equation}
It follows from $\frac{d}{ds}\sum_ip_i\ln r_i=\sum_{i,j}L_{ij}(p_j\ln r_i-q_jr_i)$ and $L_{jj}=-\sum_{i\ne j}L_{ij}$; see e.g.\
\cite{HilderPeletierSharmaTse}. No stationarity of $q$ is needed.

\emph{Idea.} A label records whether the path has already visited $a$. Mass arriving at $a$ for the first time crosses from ``new'' to ``old''; returning mass is already ``old''. On the labelled chain the crossing edges are irreversible, so the relative entropy dissipated on them can be isolated, and it is paid only by the first-entry flux. The reference law on the labelled chain is not stationary, which is why identity~\eqref{eq:diss} is needed for two arbitrary solutions.

\begin{lemma}\label{lem:step3}
$\displaystyle\Sigma(t)\ \ge\ \int_0^t\varphi_\pi(s)\,B\bigl(r_0(s),x(s)\bigr)\,ds .$
\end{lemma}
\begin{proof}
Let $Y$ be the chain on the states $(y,\mathrm{new})$, $y\ne a$, and $(y,\mathrm{old})$, all $y$, whose jumps copy those of $X$, except that
a jump from $(y,\mathrm{new})$ into $a$ goes to $(a,\mathrm{old})$. The label old is absorbing and $a$ exists only as $(a,\mathrm{old})$.
Let $\tilde p_0$ put $p_0(y)$ on $(y,\mathrm{new})$ for $y\ne a$ and $p_0(a)$ on $(a,\mathrm{old})$; let $\tilde\pi_0$ be the same with $\pi$.
Let $\tilde p_s,\tilde\pi_s$ be their evolutions under $Y$. Note that $\tilde\pi_s$ is not stationary for $Y$.

(i) Forgetting the label maps $Y$ onto $X$, so $\tilde p_s$ projects to $p_s$ and $\tilde\pi_s$ projects to $\pi$ for all $s$.
(ii) The labelling at time $0$ is injective, so $D(\tilde p_0\|\tilde\pi_0)=D(p_0\|\pi)$, and data processing under the projection gives
$D(\tilde p_t\|\tilde\pi_t)\ge D(p_t\|\pi)$. Hence $\Sigma(t)\ge D(\tilde p_0\|\tilde\pi_0)-D(\tilde p_t\|\tilde\pi_t)$.
(iii) Support: $\mathrm{supp}\,\tilde p_0\subseteq\mathrm{supp}\,\tilde\pi_0$, and for $s>0$, $\tilde\pi_s$ is positive on every state of $Y$
reachable from $\mathrm{supp}\,\tilde\pi_0$, which contains $\mathrm{supp}\,\tilde p_s$. We apply \eqref{eq:diss} on $[\delta,t]$ (restricted to
these states) and let $\delta\to0$, using continuity of $s\mapsto D(\tilde p_s\|\tilde\pi_s)$ at $0$.
(iv) All terms in \eqref{eq:diss} are nonnegative; keep only the edges $(y,\mathrm{new})\to(a,\mathrm{old})$. Since all mass at $a$ is
labelled old and $\tilde\pi_s(a,\mathrm{old})=\pi_a$ by (i), the density ratio at $(a,\mathrm{old})$ is $x(s)$. The $\tilde\pi$-flux through
these edges is $\sum_{y}Q_{ay}\tilde\pi_s(y,\mathrm{new})=\varphi_\pi(s)$, and the $\tilde p$-flux is $\varphi_{p_0}(s)$. The map
$(u,v)\mapsto vB(u/v,x)$ is jointly convex (a perspective), so the sum over $y$ is at least $\varphi_\pi B(r_0,x)$. Integrate over $[0,t]$.
\end{proof}

\paragraph{Step 4: a scalar inequality and Cauchy--Schwarz.}
\begin{lemma}\label{lem:kappa}
For $r>x>0$, $(r-x)^2=\kappa(r/x)\,r\,B(r,x)$ with $\kappa<2$.
\end{lemma}
\begin{proof}
The identity is the definition of $\kappa$ with $z=r/x$, since $B(r,x)=x(z\ln z-z+1)$. Let $F(z)=2z(z\ln z-z+1)-(z-1)^2$. Then $F(1)=0$ and
$F'(z)=4(z\ln z-z+1)>0$ for $z>1$, so $\kappa<2$.
\end{proof}
On $\{r_0>x\}$, Lemma~\ref{lem:kappa} gives $\varphi_\pi(r_0-x)=\sqrt{\varphi_\pi B(r_0,x)}\sqrt{\varphi_\pi r_0\,\kappa(r_0/x)}$. By
Cauchy--Schwarz, Lemma~\ref{lem:comparison} and Lemma~\ref{lem:step3},
\[
\bigl(p_t(a)-p_0(a)\bigr)_+^2\le\Bigl(\int_0^t\varphi_\pi(r_0-x)_+\Bigr)^2\le\Sigma(t)\int_{\{r_0>x\}}\varphi_{p_0}\,\kappa(r_0/x),
\]
since $\varphi_\pi r_0=\varphi_{p_0}$. This is Proposition~\ref{prop:refine}; with $\kappa<2$ and $\int_0^t\varphi_{p_0}=\Pent(t)$ it gives
Theorem~\ref{thm:main}. \qed

\section{Sharpness: proof of Proposition~\ref{prop:sharp}}\label{sec:sharp}

By Remark~\ref{rem:neareq}, an inequality with constant $C$ forces $c_a(t)\le\frac C2\Pr_\pi(X_0\ne a,\tau_a\le t)$ for every chain and
time. Consider the directed cycle $0\to1\to\dots\to n-1\to0$ with unit rates, $\pi$ uniform and $a=0$. Then $Q=S-I$ with $S$ the cyclic
shift, $T=I+tQ+O(t^2)$ and $\Pi^{-1}=nI$, so
\[
G=n(I-T^{\mathsf T}T)=-nt(Q+Q^{\mathsf T})+O(t^2)=nt\,L_n+O(t^2),
\]
with $L_n$ the Laplacian of the undirected $n$-cycle. Since $T$ is doubly stochastic, $G\1=0$; on $\{\sum w=0\}=\1^\perp$, $nL_n\ge n\lambda_2(L_n)>0$.
The numerator is $(Tw)_0-w_0=t(w_{n-1}-w_0)+O(t^2)$. The supremum of a ratio of quadratic forms with a positive definite denominator
depends continuously on the coefficients, so
\[
\frac{c_0(t)}t\ \longrightarrow\ \frac1n\sup_{w\perp\1}\frac{(w_{n-1}-w_0)^2}{w^{\mathsf T}L_nw}=\frac{R_{\rm eff}(n-1,0)}n=\frac{n-1}{n^2},
\]
where $R_{\rm eff}$ is the effective resistance between neighbours of a ring of unit resistors, $1\parallel(n-1)=(n-1)/n$. Also
$\Pr_\pi(X_0\ne0,\tau_0\le t)=t/n+O(t^2)$. Hence $c_0/\Pr_\pi\to(n-1)/n$, so $C/2\ge(n-1)/n$ for all $n$, i.e.\ $C\ge2$. \qed

\begin{remark}
Detailed balance does not change the constant. For reversible chains, $c_a(t)\to\pi_a(1-\pi_a)$ and $\Pr_\pi(X_0\ne a,\tau_a\le t)\to1-\pi_a$
as $t\to\infty$ \cite{W3II}, so the ratio tends to $\pi_a$, which can be arbitrarily close to $1$. At short times the reversible ratio tends to
$1/2$, which is where \eqref{eq:DF} gains over \eqref{eq:main}.
\end{remark}

\section{Sharpness for the leader: proof of Theorem~\ref{thm:leadersharp}}\label{sec:leader}

\paragraph{Heavy rings.} Let $H=0$ and light states $1,\dots,n-1$, with rates $j\to j+1$ equal to $1$ for light $j$ ($n\equiv0$) and $H\to1$
equal to $R/n$. Then $\pi_H=1/(1+R(n-1)/n)$, every light state has $\pi_L=\pi_HR/n$, and every edge carries the stationary flux $\pi_L$. For
$R<n$, $\pi_H$ is the strict maximum of $\pi$. These are the rings along which \cite{W3} found the largest efficiencies.

\paragraph{Step 1: from one vector to a finite chain.} \cite{W3} defines $L^+(T)=\sup\{2(\max_i(Tu)_i-\max_iu_i)/\sqrt{u^{\mathsf T}Gu}:
\sum_iu_i\ge0,\ \max_iu_i\ge0,\ u^{\mathsf T}Gu>0\}$. Since $T\pi=\pi$ and $G\pi=0$, adding $c\pi$ to $w$ changes neither $(Tw)_H-w_H$ nor
$w^{\mathsf T}Gw$, and for $c$ large $H$ is the maximum of both $w+c\pi$ and $T(w+c\pi)$, because $\pi_H>\pi_L$; the constraints
$\sum\ge0$, $\max\ge0$ also hold. Hence $L^+(T)\ge2((Tw)_H-w_H)/\sqrt{w^{\mathsf T}Gw}$ whenever $(Tw)_H>w_H$. By the frozen-reservoir
lemma \cite[Lemma~17]{W3}, a reservoir of weight $1-c$ attached with exchange rate $\delta\to0$ gives finite irreducible chains whose
near-equilibrium efficiency tends to $\sqrt c$ times the $L^+$-quotient; let $c\to1$. It therefore suffices to find vectors $w$ on heavy rings with
\begin{equation}\label{eq:rho}
\rho_n:=\frac{((Tw)_H-w_H)^2}{w^{\mathsf T}Gw\,(1-\pi_H)}\ \longrightarrow\ \tau\qquad(n\to\infty,\ t=\tau n)
\end{equation}
for fixed $R>0$ and $\tau\in(0,1)$: the quotient then tends to $2\sqrt{\tau R/(1+R)}$, and $\tau\to1$, $R\to\infty$ give $2$.

\paragraph{The vector.} Let $s_j=(n-j)/n$ be the distance from light state $j$ to $H$ along the flow, and $u=w/\pi$ with $u_H=0$,
$u_j=1/R+s_j$ for $s_j\le\tau$, and $u_j=(1/R+\tau)(1-s_j)/(1-\tau)$ for $s_j>\tau$. It is linear with slope $1$ on the part that reaches $H$
within the window, falls linearly to $0$ at the state after $H$, and jumps by $1/R$ where the flow enters $H$. Its slopes are at most
$L_*=\max(1,U/(1-\tau))$, with $U=1/R+\tau$.

\paragraph{Step 2: proof of \eqref{eq:rho}.} Write $u(s)=e^{sQ}w/\pi$.
(a) For light $j$, $\dot u_j=u_{j-1}-u_j$ ($u_0=u_H$), and $\dot u_H=(R/n)(u_{n-1}-u_H)$; all values stay in $[0,U]$.
(b) For stationary $\pi$, $\frac{d}{ds}\sum_i\pi_iu_i^2=-\sum_{i\ne j}Q_{ij}\pi_j(u_j-u_i)^2$, so
$w^{\mathsf T}Gw=\pi_L\int_0^t\sum_{\rm edges}(\Delta u)^2ds=D_H+D_L$, where $D_H$ is the contribution of the edge $n-1\to H$. The numerator is
$\pi_H(u_H(t)-u_H(0))$.
(c) The differences $d_j=u_{j-1}-u_j$, $j=1,\dots,n-1$, satisfy $\dot d_j=d_{j-1}-d_j$ ($j\ge2$) and $\dot d_1=\dot u_H-d_1$, so each $d_j(s)$ is
a convex combination of initial differences and of values of $\dot u_H$. Hence $|d_j|\le C/n$ with $C=\max(L_*,RU)$, and
$D_L\le\pi_L(n-1)(C/n)^2\tau n\le\pi_HR\tau C^2/n$.
(d) With $N_s\sim\mathrm{Pois}(s)$, $u_{n-1}(s)$ is the mean of $u^0$ at distance $(N_s+1)/n$ on $\{N_s\le n-2\}$, up to a term bounded by
$U\Pr(N_{\tau n}\ge n-1)\le U\exp(-(n-1)(\tau_n-1-\ln\tau_n))$, $\tau_n=\tau n/(n-1)<1$ (Chernoff; here $\tau<1$ is used). Since
$\mathbb E|(N_{\sigma n}+1)/n-\sigma|\le1/n+\sqrt{\sigma/n}$,
$\sup_{\sigma\le\tau}|u_{n-1}(\sigma n)-(1/R+\sigma)|\le\varepsilon_n=O(n^{-1/2})$.
(e) $m_n(\sigma)=u_H(\sigma n)$ solves $m'=R(u_{n-1}(\sigma n)-m)$, $m(0)=0$; the solution with input $1/R+\sigma$ is $m=\sigma$, and
$|m_n-\sigma|\le\varepsilon_n$ by variation of constants.
(f) The numerator is $\pi_H(\tau+O(\varepsilon_n))$, and $D_H=\pi_Ln\int_0^\tau(u_{n-1}(\sigma n)-m_n)^2d\sigma=(\pi_H\tau/R)(1+O(R\varepsilon_n))$. With
$D_L=O(1/n)$, the quotient $((Tw)_H-w_H)^2/w^{\mathsf T}Gw$ tends to $\pi_HR\tau$, and $1-\pi_H=\pi_HR(n-1)/n$ gives \eqref{eq:rho}. \qed

\begin{remark}
In the continuum ring (light density $R/(1+R)$, transport at unit speed, $H$ a trap with exit rate $R$) all dissipation occurs at $H$, at rate
proportional to $(u-m)^2$ with $m'=R(u-m)$; hence $\rho=(\Delta m)^2/\int_0^\tau m'^2\le\tau$, with equality exactly for $m(\sigma)=\sigma$, i.e.\
for the vector above. This is the value $F(\tau,R)=\tau$ of \cite{W3II}. On finite rings a jump inside the light part is penalized by the
spreading of the front: a sharp cut at $s=\tau$ gives only $\rho=0.72$ at $n=3200$ ($R=2$, $\tau=0.8$) and grows slowly, while the continuous ramp gives $0.79$ and converges.
\end{remark}

\section{Numerical checks}\label{sec:numerics}
All steps were checked in Python (numpy, scipy, mpmath); scripts are provided as ancillary files.
\begin{itemize}[leftmargin=*,itemsep=1pt]
\item Inequality~\eqref{eq:step2}: 317 cases (random chains, $d=3$--$6$, heavy rings); maximum ratio $0.99968$; adversarial search
$0.999985$.
\item Lemma~\ref{lem:step3}: 202 cases, lifted entropy computed exactly by matrix exponentials; identity~\eqref{eq:diss} matches a numerical
derivative to $1.3\cdot10^{-7}$; the projection of $\tilde\pi_s$ equals $\pi$ to $10^{-10}$; adversarial maximum $0.996$ on a fine grid (a
coarse grid gave spurious values above $1$ that disappear under refinement).
\item Theorem~\ref{thm:main} and Proposition~\ref{prop:refine}: no violation; maximal ratio for Proposition~\ref{prop:refine} $0.893$
(119 cases); its right-hand side is a median $0.82$, at least $0.17$, of that of \eqref{eq:main}.
\item Proposition~\ref{prop:sharp}: $c_0/\Pr_\pi=(n-1)/n$ to five digits for $n=3,\dots,100$ at $t=10^{-3}$; a finite deviation along the
optimal direction gives $(\Delta p)^2/(2\Sigma\Pent)=0.8988$ ($n=10$, $\varepsilon=10^{-3}$; limit $0.9$).
\item Theorem~\ref{thm:leadersharp}: $\rho_n$ for the vector of Section~\ref{sec:leader} at $n=100,\dots,1600$ is $0.648$, $0.706$, $0.745$,
$0.770$, $0.784$ ($R=2$, $\tau=0.8$) and $0.543,\dots,0.595$ ($R=2$, $\tau=0.6$); $n\max_j|d_j|=6.500=C$ at every $n$; the light share of the
dissipation decreases as $1/n$ ($0.189\to0.020$); the error of the arriving profile times $\sqrt n$ stays near $2.8$. End to end: on the $401$-state chain made of the ring ($n=400$, $R=2$, $\tau=0.8$) and a frozen reservoir ($c=0.99$, $\delta=10^{-8}$), a genuine deviation $\varepsilon=10^{-4}$ along this vector gives leader efficiency $g/\sqrt{\Sigma/2}=1.3997$, against the predicted $\sqrt c$ times the quotient, $1.4022$; $H$ leads at both times.
\item Proposition~\ref{prop:baseline}: 158 cases, maximal ratio $0.40$; $\Pent/\Nin$ has median $0.92$, minimum $0.09$.
\item Equation~\eqref{eq:DF}: see Section~\ref{sec:compare}.
\end{itemize}
Every apparent violation found during this work was a floating-point or discretization artifact and disappeared under high-precision
recomputation or grid refinement.

\section{Open problems}\label{sec:open}
\begin{enumerate}[leftmargin=*,itemsep=1pt]
\item \emph{Interpolation.} Is there a bound that reduces to \eqref{eq:DF} at short times (under detailed balance at $a$) and to
\eqref{eq:main} at long times? Step~3 uses only the entry edges; using the exit edges as well seems necessary.
\item \emph{Rates.} How fast do finite heavy rings approach the continuum? Numerically the deficit in \eqref{eq:rho} decreases roughly as
$1/n$ for $\tau<1$ and much more slowly at $\tau=1$.
\item \emph{Time-dependent rates.} Step~1 uses that all excursions have the same law. Does Theorem~\ref{thm:main} hold for driven
protocols $Q(s)$, with $\Sigma$ the non-adiabatic entropy production?
\item \emph{Countable state spaces and diffusions,} where first entry into a point must be replaced by entry into a set.
\end{enumerate}

\section*{Author contribution and use of AI tools}
The research question and the programme are the author's. AI assistants (Claude, Anthropic; ChatGPT, OpenAI) were used for literature search,
for drafting and checking derivations, for writing the numerical verification code, and for an independent audit of the proof. All results
were checked with independent numerical computations. The author takes full responsibility for the content.

\section*{Data and code availability}
Python scripts reproducing every number in this paper are provided as ancillary files.

\end{document}